\documentclass[11pt,a4paper]{article}
\usepackage[a4paper,vmargin={3.5cm,3.5cm},hmargin={2.5cm,2.5cm}]{geometry}
\usepackage{amsmath,amssymb,amsthm}
\usepackage[hidelinks]{hyperref}
\usepackage{titlesec} 
\titleformat{\section}[block]
{\normalfont \large\bfseries}
{\thesection}{1.2em}{\bfseries}
\titleformat{\subsection}[block]
{\normalfont \normalsize \bfseries}
{\thesubsection}{0.9em}{\bfseries}
\titlespacing{\paragraph}{%
	0pt}{
	0.5\baselineskip}{
	1em}

\usepackage{setspace}
\newtheorem{theorem}{Theorem}
\newtheorem{lemma}[theorem]{Lemma}
\newtheorem{proposition}[theorem]{Proposition}
\newtheorem{remark}[theorem]{Remark}
\newcommand{\Z}{\mathbb Z}
\newcommand{\Pp}{\mathbb P}
\newcommand{\Ee}{\mathbb E}
\newcommand{\ind}{\mathbf 1}
\newcommand{\Ran}{\mathcal R}
\DeclareMathOperator{\supp}{supp}
\title{\textsc{Avoiding a point in a four-dimensional\\
size-conditioned critical branching random walk}}
\author{Quan Shi\footnote{State Key Laboratory of Mathematical Sciences, Academy of Mathematics and Systems Science, Chinese Academy of Sciences; {quan.shi@amss.ac.cn}}} 

\date{\today}
\begin{document}
	\maketitle
\begin{abstract}
Let $\mathcal T_n$ be a critical Galton--Watson tree conditioned to have $n$ vertices. We prove that a branching random walk on $\Z^4$ indexed by $\mathcal T_n$ avoids a fixed point with probability of order $(\log n)^{-2}$ as $n\to\infty$.  This answers a  question posed by Le Gall \cite{legall}. 
Our approach follows that of \cite{legall}. We first estimate the avoidance probability for a pruned Kesten tree and then transfer this estimate to $\mathcal T_n$.
\end{abstract}

\section{Introduction}
We consider a discrete-time branching random walk on $\mathbb{Z}^4$ with offspring distribution $\mu=(\mu_k)_{k\geq 0}$ and i.i.d.\ jumps with common law given by a probability $\gamma$ on $\mathbb{Z}^4$, independent of the genealogical tree. At each time step, each particle at $y\in\mathbb{Z}^4$ is
replaced by $U$ children, where $U$ has law $\mu$. Conditional on $\{U=k\}$, the children are placed at $y+Z_1,\ldots,y+Z_k$, where $Z_1,\ldots,Z_k$ are independent with common law $\gamma$. Different particles evolve independently. For $x\in \mathbb{Z}^4$, write $\Pp_x$ for the law of the branching random walk starting from a single initial particle at $x$. 

In this paper we focus on the critical case with mean offspring $\sum_{k\ge 1} k \mu_k =1$. We assume that the variance is finite $\eta^2= \sum_{k\ge 1} k(k-1) \mu_k\in (0,\infty)$, and there exists a finite exponential moment $\sum_{k\ge 0} e^{\rho k} \mu_k$ for some $\rho>0$. We also assume that $\gcd\{k\ge1:\mu(k)>0\}=1$.  For the jump law $\gamma$,  we assume that it is centered, has finite support generating $\Z^4$ as a group, and has covariance matrix $\sigma^2 I_4$. 

The branching random walk is indexed by a rooted ordered Galton--Watson tree $\mathcal T$ with offspring law $\mu$. 
Each vertex $v\in \mathcal{T}$ represents a particle and is labelled by its position denoted by $\ell_v\in \mathbb{Z}^4$. 
Under $\Pp_x$ the root has label $x$. 
Write $\Ran(\mathcal T)= \{\ell_v\colon v\in \mathcal{T} \}$ for the set of all labels, and $\#\mathcal T$ for the number of vertices. 
Since $\mu$ is critical, it is well-known that $\#\mathcal T$ is finite almost surely. 
Under our aperiodicity and moment
assumptions, \cite[(2.24), with $\delta=1$]{fjw} gives the local estimate 
\begin{equation}\label{eq:GW-local}
	\Pp(\#\mathcal T=n)= \frac{n^{-3/2}}{\eta\sqrt{2\pi}}\bigl(1+O(n^{-1/2})\bigr).
\end{equation}
In particular there exists $C>0$ such that $\Ee(\#\mathcal T\wedge N)\le C\sqrt N$ for all $N\ge 1$.
For each $n\ge 1$ with $\Pp(\#\mathcal T=n)>0$, let $\mathcal T_n$ be the conditional tree of $\mathcal{T}$ given $\{\#\mathcal T=n\}$. When $\mu$ is geometric of parameter $1/2$,
$\mathcal T_n$ is uniformly distributed over rooted ordered trees with $n$ vertices. Let $\Ran(\mathcal T_n)$ be the set of labels of $\mathcal T_n$, thus it is the range of the branching random walk conditioned to have total progeny $n$. 
Our main result estimates the probability that the size-conditioned branching random walk avoids the origin.


\begin{theorem}\label{thm:main}
	For every fixed $x_0\in\Z^4\setminus\{0\}$,
	\[
	\lim_{n\to\infty}(\log n)^2\,\Pp_{x_0}\bigl(0\notin\Ran(\mathcal T_n)\bigr)
		=16 h(x_0).
	\]
	Here the limit is taken through integers $n$ for which $\mathbb{P}(\#\mathcal T=n)>0$.
	The function $h$ is defined by the Kesten-tree limit \eqref{eq:fixed} in
		Proposition~\ref{prop:barriers}. It satisfies $0<h(x_0)<\infty$ and
		$h(y)\sim(\log|y|)^2$ as $|y|\to\infty$.
\end{theorem}

Note that the factor $16$ arises from applying the Kesten-tree estimate at level $n^{1/4}$, since  $(\log n^{1/4})^{-2} = 16 (\log n)^{-2}$. 

For $d=1,2,3$, Le Gall proved that $\Pp_{x_0}(0\notin\Ran(\mathcal T_n))=n^{-\alpha/4+o(1)}$, where $\alpha =4$ when $d=1$, $\alpha=2\sqrt{2}$ when $d=2$, and $\alpha=(\sqrt{17}-1)/2$ when $d=3$, and asked whether it decays
logarithmically for $d=4$ \cite[Theorem~1 and the end of the introduction]{legall}. His proof first computes the probability that the Kesten tree avoids the origin until its spine reaches a radius. He then compares a pruned Kesten tree with the ancestral line of a uniform vertex of $\mathcal T_n$ and the subtrees attached to that line. 
The difference between these regimes can already be seen on the Kesten tree.
When the spine starts at distance $r$ from the origin and is stopped on leaving
the ball of radius $2r$, the avoidance probability tends to $2^{-\alpha}$ in
dimensions $d\le3$ and to one in dimension $d=4$. 

For the unconditioned tree in dimension $4$, it is known that 
\begin{equation}\label{eq:Zhu}
\Pp_y(0\in\Ran(\mathcal T))\sim\frac{2\sigma^2}{\eta^2|y|^2\log|y|}, \qquad |y|\to\infty,
\end{equation}
where $|y|$ denotes the Euclidean norm.
Le Gall and Lin
\cite[\S5.1]{lg-lin} observed that a second-moment estimate gives the
lower bound $c/(|y|^2\log|y|)$ for large $|y|$, whereas Zhu proved the upper
bound of the same order \cite[Theorem~1.1]{zhu-upper} and subsequently identified the leading constant in \cite[Theorem~1.1]{zhu}.

\paragraph{Strategy of the proof}
Our proof follows the strategy of Le Gall \cite{legall}. We first work on the Kesten tree and prune it when the spatial label along its spine first reaches a prescribed level.  Proposition~\ref{prop:barriers} establishes a corresponding estimate for the avoidance probability of this pruned Kesten tree. 

We then compare the pruned Kesten tree with the Galton--Watson tree conditioned to have $n$ vertices. For this comparison, we use an identity for a tree with a uniformly chosen vertex obtained by \cite[p.~10]{legall}, in the form stated in Lemma~\ref{lem:prune}.
Note that, in dimension $4$, the avoidance probability decays at order $(\log n)^{-2}$, whereas in lower dimensions is of order $n^{-\alpha/4+o(1)}$. We benefit from this slower decay when comparing the two trees, as it allows us to tolerate larger error terms. 

\section{The Kesten tree}
The Kesten tree $\mathcal T_\infty$ is the local limit of a critical Galton--Watson tree conditioned to survive to generation $j$, as $j\to \infty$. 
On the Kesten tree $\mathcal T_\infty$, the vertex at height $j$ on the
spine has $U_j$ children, with $\Pp(U_j=k)=k\mu_k$. One child, chosen
uniformly, continues the spine. The other $U_j-1$ children carry independent
copies of $\mathcal T$. These choices are independent at different heights.
The labels $(S_j)_{j\ge0}$ on the spine form a random walk with transition
operator 
\begin{equation}\label{eq:P}
Pg(y)=\sum_z\gamma(z)g(y+z), \qquad y\in \mathbb{Z}^4. 
\end{equation} 

For any $b\ge 0$, set 
\[
\tau_b=\inf\{j\ge0:|S_j|\ge b\}.
\]
Let $\mathcal P_b^\infty$ be the set of all of vertices belonging to the spine segment $[0,\tau_b]$ together with every subtree attached strictly before that height $\tau_b$. For the pruned tree $\mathcal P_b^\infty$, we distinguish the vertex at height $\tau_b$ on the spine with label $S_{\tau_b}$. Let $H_b=\Ran(\mathcal P_b^\infty)$ be the set of all labels. 

For the unconditioned tree let $q(y)=\Pp_y(0\in\Ran(\mathcal T))$. A child off the spine first makes a jump of law $\gamma$ and then starts an independent copy of the unconditioned branching random walk.
Thus $Pq(y)$ is the probability that its subtree hits the origin when its parent is at $y$. 
This leads to the following recursive relation. 
With
$f(s)=\sum_k\mu(k)s^k$, set 
\begin{equation}
	\kappa(y)=1-f'(1-Pq(y)), \qquad y\ne 0
\end{equation}
and $\kappa(0)=1$. 


\begin{lemma}
For $b> 0$ and $y\in \mathbb{Z}^4$, let $u_b(y)=\Pp_y(0\notin H_b)$.
	We have $u_b(y)=1$ for all $|y|\ge b$ and 
	\begin{equation}\label{eq:recursion}
			u_b(y) =(1-\kappa(y))Pu_b(y), \qquad |y|<b. 
	\end{equation}
\end{lemma}
\begin{proof}
	When $|y|\ge b$, we have $\tau_b =0$ and by definition $H_b=\{y\}$, so we have  $u_b(y)=1$.
	
At $y=0$, both sides of \eqref{eq:recursion} vanish. For $0<|y|<b$, we decompose at the first step. 
Recall that $U_0$ is the number of children of the root.  For every $j\le U_0 -1$, write $\ell_j$ for the label of the $j$-th child (not considering the child on the spine). Then given $U_0$, these $U_0 -1$ side subtrees are independent  branching random walks indexed by unconditioned trees, starting from $\ell_j$ respectively.  The subtree rooted at the spine
child is an independent Kesten tree started at its label $S_1$. 
It follows that
\[
u_b(y) = 
\mathbb{E}_y \bigg[u_b(S_1)\prod_{j\le  U_0 -1} \Pp_{\ell_j}(0\not\in\Ran(\mathcal T)) \bigg]= Pu_b(y)\sum_{k\ge 1} k\mu_k  (1-P q(y))^{k-1}, 
\]
where we use the independence of $S$, $ U_0$ and the labels $(\ell_j)$.  
\end{proof}
Bounded jumps give $Pq(y)\sim q(y)$, and
$1-f'(1-s)\sim f''(1) s=\eta^2 s$ as $s\downarrow 0$. Hence
\begin{equation}\label{eq:killing}
	\kappa(y)\sim\eta^2q(y)\sim\frac{2\sigma^2}{|y|^2\log|y|}, \qquad |y|\to \infty. 
\end{equation}
We also notice that 
$\kappa(y)\in (0,1)$ for $y\ne0$.

The main result of this section is the four-dimensional analogue of \cite[Propositions 3-4]{legall}. Let $D=\max_{z\in\supp\gamma}|z|$ be the maximal jump length. 
\begin{proposition}\label{prop:barriers}
The avoidance probability satisfies
\begin{equation}\label{eq:moving-relative}
 \lim_{|y|\to\infty}\ \sup_{b\ge |y|}
 \left|\frac{(\log b)^2 u_b(y)}{(\log|y|)^2}-1\right|=0 .
\end{equation}
Moreover, for every $y\in\Z^4$, the limit
\begin{equation}\label{eq:fixed}
 h(y):=\lim_{b\to\infty}(\log b)^2u_b(y)
\end{equation}
exists. We have $h(0)=0$, $0<h(y)<\infty$ for $y\ne0$, and
\[
 h(y)=(1-\kappa(y))Ph(y),\qquad
 \lim_{|y|\to\infty}\frac{h(y)}{(\log|y|)^2}=1.
\]
\end{proposition}

\paragraph{A continuum heuristic.}
Iterating the first-step recursion \eqref{eq:recursion} gives a product
along the spine. We can also write the recursion as a difference equation.
For $0<|y|<b$ these identities read
\[
 u_b(y)=\Ee_y\!\bigg[\prod_{j<\tau_b}(1-\kappa(S_j))\bigg],
 \qquad
 (P-I)u_b(y)=\frac{\kappa(y)}{1-\kappa(y)}\,u_b(y).
\]
For comparison, take $d\in\{1,2,3\}$ and jump covariance $\sigma^2 I_d$.
For an ordinary tree, Le Gall and Lin \cite[Theorem~7]{lg-lin} give
$q(y)\sim (8-2d)\sigma^2/(\eta^2|y|^2)$ as $|y|\to\infty$.
Therefore, 
\[
 \kappa(y)=1-f'(1-Pq(y))\sim\eta^2Pq(y)
          \sim\frac{(8-2d)\sigma^2}{|y|^2}.
\]
Start a standard Brownian motion $B$ in $\mathbb R^d$ at $y$, where $0<|y|<b$ and let $T_b$ be its first exit time from the ball
of radius $b$. 
By the continuum tree analogue, Le Gall \cite[Lemma~2 and the remark after
the lemma]{legall}  identifies the probability that none of the subtrees branching off the spine until $T_b$ hits label 0 by  the exponential
\[
\Ee_y\bigg[\exp\{-\int_0^{T_b}V(B_s)\,ds\}\bigg]=(|y|/b)^\alpha, 
\]
where $V(x)=(8-2d)/|x|^2$ is given by the order of $\kappa$, and $\alpha$ is the positive root of  $\alpha(\alpha+d-2)/2=8-2d$. 
In Feynman--Kac form the same expectation
is the bounded radial solution of  
\begin{equation}\label{eq:DE}
	\tfrac12\Delta v=Vv
\end{equation}
 with $v(y)=1$ for $|y|=b$.
We easily check that $y\mapsto (|y|/b)^\alpha$ gives a solution of the differential equation.
We also see that \eqref{eq:DE} is approximately the continuum version of the difference equation \eqref{eq:recursion}, since at large
$|y|$, the second-order part of $P-I$ is $(\sigma^2/2)\Delta$ and $\kappa/(1-\kappa)\sim\kappa$. 

In dimension four, \eqref{eq:killing} suggests taking
$V(y)=2/(|y|^2\log|y|)$ in \eqref{eq:DE}. On $1<|y|<b$, the function
\[
 v(y)=\frac{\log|y|\,(\log|y|+1)}{\log b\,(\log b+1)}
\]
solves this equation with $v(y)=1$ at $|y|=b$. 
This suggests the order $(\log|y|)^2/(\log b)^2$. One should be able to prove it by using arguments as in \cite{legall}, via the Brownian motion appropriation. Here we give an alternative approach by directly using the exact discrete recursion \eqref{eq:recursion}.

\subsection{Proof of Proposition~\ref{prop:barriers}}
To simplify the notation, we
set
\[
Kg(y):=(1-\kappa(y))Pg(y), 
\]
So \eqref{eq:recursion} for the function  $y\mapsto u_b(y):=\Pp_{y}(0\notin H_b)$ can be rewritten as $K u_b = u_b$. 
To give lower and upper bounds for $u_b$, we look for subharmonic functions for the operator $K$ and apply the maximum principle. For every $a>0$, let 
\[
h_a(y)=(\log(|y|\vee 2))^a, \qquad y\in \mathbb{Z}^4. 
\]
\begin{lemma}\label{lem:functions}
	Fix $0<\varepsilon<1$ and define
	\[
	h_-(y)=h_2(y)+h_{2-\varepsilon}(y),
	\quad 
	h_+(y)=h_2(y)-h_{2-\varepsilon}(y), \qquad y\in \mathbb{Z}^4.
	\]
	Then, for all sufficiently large $|y|$,
	\[
	Kh_-(y)\le h_-(y)
	\qquad\text{and}\qquad
	Kh_+(y)\ge h_+(y).
	\]
\end{lemma}

To explain the appearance of the leading term $h_2$, let us first give some estimates on $K h_{a}$. 
In four dimensions, $\nabla\log|y|=y/|y|^2$ and
$\Delta\log|y|=2/|y|^2$. Applying the chain rule to $(\log|y|)^a$ gives, for large $y$, 
\[
\Delta h_a(y)=
\frac{2a(\log|y|)^{a-1}+a(a-1)(\log|y|)^{a-2}}{|y|^2}.
\]
Let $Z$ have law $\gamma$. For large $|y|$, Taylor's
expansion along the segment from $y$ to $y+Z$ gives
\[
Ph_a(y)-h_a(y)
=\nabla h_a(y)\cdot\Ee [Z]+
\tfrac12\sum_{i,j=1}^4\partial_{ij}h_a(y)\,\Ee[Z_iZ_j]
+\Ee[\mathcal E(y,Z)].
\]
Since $\Ee [Z]=0$ and $\Ee[Z_i Z_j]=\sigma^2\ind_{\{i=j\}}$, the first
term vanishes and the second is $(\sigma^2/2)\Delta h_a(y)$.
For large $|y|$, the chain rule bounds each third derivative of $h_a$ by
$C_a|y|^{-3}(\log|y|)^{a-1}$. Since $|Z|\le D$, the same estimate,
up to a constant, holds along the segment from $y$ to $y+Z$. Hence
$|\mathcal E(y,Z)|\le C_{a,D}|y|^{-3}(\log|y|)^{a-1}$.
It follows that
\begin{equation}\label{eq:Ph-h}
	 Ph_a(y)-h_a(y)
	=\frac{a\sigma^2(\log|y|)^{a-1}}{|y|^2}
	+\frac{a(a-1)\sigma^2(\log|y|)^{a-2}}{2|y|^2}
	+O_{a,D}\!\left(\frac{(\log|y|)^{a-1}}{|y|^3}\right).
\end{equation}
In particular, $Ph_a(y)/h_a(y)\to1$. Subtracting $\kappa(y)Ph_a(y)$
and using \eqref{eq:killing} gives
\begin{equation}\label{eq:drift}
 Kh_a(y)-h_a(y)
 =\bigl((a-2)\sigma^2+o(1)\bigr)
   \frac{(\log|y|)^{a-1}}{|y|^2}.
\end{equation}
At $a=2$ the leading term vanishes. To control the remaining drift
in Lemma~\ref{lem:functions}, we sharpen \eqref{eq:Zhu} as follows.

\begin{proposition}\label{prop:refined-hitting}
	Let $q(y)=\Pp_y(0\in\Ran(\mathcal T))$ be the probability that the
	unconditioned branching random walk started at $y\in\Z^4$ visits the
	origin. Under the standing assumptions on $\mu$ and $\gamma$, for every
	$\delta\in(0,1)$,
	\[
	q(y)=\frac{2\sigma^2}{\eta^2|y|^2\log|y|}
	+O\left(\frac{1}{|y|^2(\log|y|)^{1+\delta}}\right)
	\qquad\text{as } |y|\to\infty.
	\]
\end{proposition}
\begin{proof}
	To simplify notation, we set for $y$ outside a finite ball with fixed radius	
\[
Q(y)=\frac{2\sigma^2}{\eta^2|y|^2\log|y|},
\qquad
w(y)=\frac{1}{|y|^2(\log|y|)^{1+\delta}},
\]
and extend both functions inside the ball continuously by positive constants. Make the ball large enough such that $Q\le1$. By the branching property,
\begin{equation}\label{eq:q-rec}
	q(y)= 1-f(1-Pq(y)),\qquad y\ne0.
\end{equation}
Recall that \eqref{eq:Zhu} gives $q(y)\sim Q(y)$ as $|y|\to\infty$. 
Since the jumps are bounded, we still have 
$Pq(y)\sim PQ(y)\sim Q(y)$.

For any $R>0$, let $A_R=\{z\in\Z^4:R\le |z|\le R+D\}$ and choose
\[
C_R=1+\max_{z\in A_R}\frac{|q(z)-Q(z)|}{w(z)},\qquad
q_-=Q-C_Rw,\qquad q_+=Q+C_Rw.
\]
Then $q_-\le q\le q_+$ on $A_R$. To deduce the asymptotic behaviour of $q$, it suffices to extend this inequality to $|y|\to \infty$. 
In this direction, we next show that, for all fixed $R$ large enough, 
\begin{equation}\label{eq:q+-}
	1-f(1-Pq_+(y))\le q_+(y),\qquad
	1-f(1-Pq_-(y))\ge q_-(y),
	\qquad |y|>R+D.
\end{equation}

Before proving \eqref{eq:q+-}, let us explain how we conclude the proof by using this relation. 
Consider either the function 
$v=q-q_+$ or $v=q_--q$. In both cases, $v\le0$ on $A_R$ and $v(y)\to0$ as $|y|\to\infty$. The proof is done if we can prove $v\le 0$ on $\{|y|\ge R\}$. Suppose by contradiction that this is not the case, then it attains a
strictly positive maximum at some $y_0$ with $|y_0|>R+D$. Every possible
jump from $y_0$ stays in $\{|y|\ge R\}$, so $Pv(y_0)\le v(y_0)$. 
Using \eqref{eq:q+-} and \eqref{eq:q-rec}, we have 
\begin{align*}
	q(y) - q_+(y) \le f(1-Pq_+(y)) - f(1-Pq(y))
	 = f'(s) (Pq(y) - Pq_+(y)), \quad |y|>R+D, 
\end{align*}
where for the equality we use the mean value theorem and $s$ is a certain value between $1-Pq(y)$ and $1-Pq_+(y)$; in particular, $s\in (0,1)$ so we have $f'(s)<f'(1)=1$. 
Applying this inequality at $y_0$, we have 
\[
v(y_0)< Pv(y_0)\le v(y_0). 
\]
This gives a contradiction. Similar arguments also work for $v=q_--q$.  Thus $v\le0$ on $\{|y|\ge R\}$ for both choices of $v$,
and we conclude that
\[
Q(y)-C_Rw(y)\le q(y)\le Q(y)+C_Rw(y),\qquad |y|\ge R.
\]

It remains to prove \eqref{eq:q+-}. 
For $p>0$, radial differentiation in dimension four gives
\[
\Delta\!\left(\frac{1}{|y|^2(\log|y|)^p}\right)
=\frac{2p}{|y|^4(\log|y|)^{p+1}}
+\frac{p(p+1)}{|y|^4(\log|y|)^{p+2}}.
\]
The third derivatives are $O(|y|^{-5}(\log|y|)^{-p})$. 
Thus, by the
same Taylor expansion as in the proof of \eqref{eq:drift},
\begin{equation}\label{eq:log-p}
	(P-I)\!\left(\frac{1}{|y|^2(\log|y|)^p}\right)
	=\frac{p\sigma^2}{|y|^4(\log|y|)^{p+1}}
	+O\!\left(\frac{1}{|y|^4(\log|y|)^{p+2}}\right).
\end{equation}
Taking $p=1$ gives 
\[
(P-I)Q(y)
=\frac{\eta^2}{2}Q(y)^2
+O\!\left(\frac{1}{|y|^4(\log|y|)^3}\right).
\]
Since $1-f(1-s)=s-\eta^2s^2/2+O(s^3)$, we get
\[
d(y):=1-f(1-PQ(y))-Q(y)
=O\!\left(\frac{1}{|y|^4(\log|y|)^3}\right).
\]
By \eqref{eq:log-p} with
$p=1+\delta$, together with $PQ\sim Q$ and $Pw\sim w$, we have
\[
(P-I)w(y)-\eta^2 PQ(y)Pw(y)
=-\frac{(1-\delta)\sigma^2+o(1)}
{|y|^4(\log|y|)^{2+\delta}}.
\]
Indeed, the two terms on the left have respective leading coefficients
$(1+\delta)\sigma^2$ and $2\sigma^2$.

Applying the expansion $1-f(1-s)=s-\eta^2s^2/2+O(s^3)$ at
$s=Pq_\pm(y)=PQ(y)\pm C_RPw(y)$ and subtracting the expansion at
$s=PQ(y)$, we obtain
\[
\begin{aligned}
	& 1-f(1-Pq_\pm(y))-q_\pm(y)\\
	& =d(y)
	\pm C_R\bigl((P-I)w(y)-\eta^2 PQ(y)Pw(y)\bigr)
	-\frac{\eta^2}{2}C_R^2(Pw(y))^2+O(Q(y)^3).
\end{aligned}
\]
Since $q/Q\to1$ by
\eqref{eq:Zhu}
we have
$
\sup_{|z|\ge R}\frac{C_Rw(z)}{Q(z)}\to 0
$, as $R\to\infty$.
Since the jumps are bounded by $D$, it follows that
$C_RPw(y)=o(PQ(y))$  as $R\to\infty$, uniformly for $|y|>R+D$.
This justifies the uniform cubic remainder in the preceding expansion and gives $C_R^2(Pw(y))^2 = o(C_R PQ(y)Pw(y))$. Also, $C_R\ge1$ and
$Q(y)^3=o(|y|^{-4}(\log|y|)^{-2-\delta})$. Consequently,
\[
1-f(1-Pq_\pm(y))-q_\pm(y)
=d(y)\mp
\frac{\bigl((1-\delta)\sigma^2+o(1)\bigr)C_R}
{|y|^4(\log|y|)^{2+\delta}},
\]
where the error tends to zero uniformly for $|y|>R+D$ as $R\to\infty$.
Since $d(y)=O(|y|^{-4}(\log|y|)^{-3})$ and $2+\delta<3$, \eqref{eq:q+-} follows. This completes the proof.  
\end{proof}

\begin{proof}[Proof of Lemma~\ref{lem:functions}]
	Fix $\delta\in(\varepsilon,1)$. 
	By Proposition~\ref{prop:refined-hitting}, we 	sharpen \eqref{eq:killing} to
	\begin{equation}\label{eq:killing-refined}
		\kappa(y)
		=\frac{2\sigma^2}{|y|^2\log|y|}
		+O\!\left(\frac{1}{|y|^2(\log|y|)^{1+\delta}}\right),
		\qquad |y|\to\infty.
	\end{equation}
	 Using this and \eqref{eq:Ph-h}, we obtain
	\[
	Kh_2(y)-h_2(y)
	=O\!\left(\frac{(\log|y|)^{1-\delta}}{|y|^2}\right)
	=o\!\left(\frac{(\log|y|)^{1-\varepsilon}}{|y|^2}\right).
	\]
	On the
	other hand, \eqref{eq:drift} with $a=2-\varepsilon$ gives
	\[
	Kh_{2-\varepsilon}(y)-h_{2-\varepsilon}(y)
	=\bigl(-\varepsilon\sigma^2+o(1)\bigr)
	\frac{(\log|y|)^{1-\varepsilon}}{|y|^2}.
	\]
	Thus adding $h_{2-\varepsilon}$ to $h_2$ gives $Kh_-\le h_-$,
	and subtracting it gives $Kh_+\ge h_+$, for all sufficiently
	large $|y|$.
\end{proof}

\begin{proof}[Proof of Proposition~\ref{prop:barriers}]
Fix $0<\varepsilon<1$ and let $h_-,h_+$ be as in
Lemma~\ref{lem:functions}. The inequalities $Kh_-\le h_-$ and
$Kh_+\ge h_+$ hold outside a finite set $F$. Since $K1=1-\kappa$
and $\min_F\kappa>0$, we may choose $C>0$ large enough that
\[
 g_-:=h_-+C,\qquad g_+:=h_+-C
\]
satisfy $Kg_-\le g_-$ and $Kg_+\ge g_+$ on all of $\Z^4$.

Write $A_b=\{z\in\Z^4:b\le |z|\le b+D\}$. Every first exit from the ball 
$B_b:= \{y\in \mathbb{Z}^4\colon |y|<b\}$ lands in $A_b$, where $u_b=1$. Both $g_+$ and $g_-$ are positive throughout $A_b$ for all sufficiently large $b$, so the boundary values satisfy
\[
\frac{g_+}{\sup_{A_b}g_+}\le 1=u_b\le\frac{g_-}{\inf_{A_b}g_-}
\qquad\text{on } A_b.
\]
We extend them inside in the same way as we prove \eqref{eq:q+-}. Take either  $w=g_+/\sup_{A_b}g_+-u_b$ or
$w=u_b-g_-/\inf_{A_b}g_-$. In both cases $w\le0$ on $A_b$. Since $g_+\le Kg_+$, $Kg_-\le g_-$, and $Ku_b=u_b$, we have $w\le Kw$ in both cases. If $w$ attains a strictly positive interior maximum at $y$ inside $B_b$, then $Pw(y)\le w(y)$ and we have 
$w(y)\le Kw(y)\le(1-\kappa(y))w(y)<w(y)$, which is absurd. It follows that $w\le 0$ on $B_b$ for both choices. 
We conclude that 
\begin{equation}\label{eq:barriers}
 \frac{g_+(y)}{\sup_{A_b}g_+}
 \le u_b(y)\le
 \frac{g_-(y)}{\inf_{A_b}g_-},
 \qquad |y|\le b.
\end{equation}
Since $\frac{g_\pm(y)}{(\log|y|)^2}
 =1+O\!\left((\log|y|)^{-\varepsilon}\right)$ as $|y|\to\infty$, and $\log|z|\sim\log b$ uniformly for $z\in A_b$, we deduce \eqref{eq:moving-relative}.

 We now fix the starting point $y$ and prove \eqref{eq:fixed}.
By \eqref{eq:barriers}, we have bounds for $(\log b)^2u_b(y)$
as $b\to\infty$. Since $\Z^4$ is countable, we can choose a sequence
$b_j\to\infty$ along which the functions $(\log b_j)^2u_{b_j}$ converge pointwise to a
nonnegative function $h$. The finite support of $\gamma$ allows us to
pass to the limit in the recursion \eqref{eq:recursion}, giving $Kh=h$. Multiplying
\eqref{eq:barriers} by $(\log b_j)^2$ and taking the limit gives
\[
 g_+(y)\le h(y)\le g_-(y),\qquad y\in\Z^4.
\]
In particular, $h(y)/(\log|y|)^2\to1$ as $|y|\to\infty$.
Since $\kappa(0)=1$, we have $h(0)=0$. For $y\ne0$, there is a step
$v\in\supp\gamma$ with $y\cdot v>0$, because $y\cdot Z$ has mean
zero and positive variance. The path $y,y+v,y+2v,\ldots$ avoids
zero and eventually reaches a site where $h>0$. Iterating $Kh=h$
along this path and using $1-\kappa>0$ off the origin gives $h(y)>0$.

It remains to identify the limit along all radii. Since $Kh=h$, by the same arguments as we have used to prove \eqref{eq:barriers}, we deduce that, for all sufficiently large $b$,
\[
 \frac{h(y)}{\sup_{A_b}h}\le u_b(y)\le
 \frac{h(y)}{\inf_{A_b}h},\qquad |y|<b .
\]
Both denominators are asymptotic to $(\log b)^2$, which yields 
\eqref{eq:fixed}.
\end{proof}

In particular, if $r\to\infty$, $r+D<b$, and
$\log r/\log b\to t\in[0,1]$, then \eqref{eq:moving-relative} gives
\begin{equation}\label{eq:shell}
 \sup_{y\in A_r}|u_b(y)-t^2|\longrightarrow0 .
\end{equation}
For example, the crossing from radius $b^{1/2}$ to $b$ has limiting
avoidance probability $1/4$. The crossing from radius $b/2$ to $b$
has limit one. We use \eqref{eq:shell} with $t=1$ to pass to
$\mathcal T_n$.

\begin{remark}
For the weaker conclusion
$\log u_b(x_0)/\log\log b\to-2$ at fixed $x_0\ne0$, it suffices to use the leading
asymptotic \eqref{eq:Zhu} and deduce directly by   \eqref{eq:drift} that $K h_{2-\varepsilon}\le h_{2-\varepsilon}$ and
 $K h_{2+\varepsilon}\ge h_{2+\varepsilon}$. Then the remaining comparison arguments are similar. 
\end{remark}

\section{The upper bound for the conditioned tree}

We follow the arguments developed by Le Gall \cite[\S6]{legall} to give a lower bound for the probability of the complement event $\Pp_{x_0}(0\in \mathcal{R}(\mathcal{T}_n))$. 
Specifically, we cut the ancestral line of a uniform vertex on $\mathcal{T}_n$ at its first spatial exit and count the labels in the descendant tree. This connects the pruned tree with the Kesten tree (Lemma~\ref{lem:prune}). The estimation for the size of a tree in Lemma~\ref{lem:volume} controls the error.

Let us first give some notation, following Le Gall \cite[\S6]{legall}. 
In a labelled tree $\xi$ with a vertex $v\in \xi$, for $j\le |v|$, let $[v]_j$ be the ancestor of $v$ at height $j$. For $k\ge 0$, set
\[
\ell_v^*(\xi)=\max_{0\le j\le |v|}|\ell_{[v]_j}(\xi)|,\qquad
U_k(v)=\min\{0\le j\le |v|:|\ell_{[v]_j}(\xi)|\ge k\}
\quad\text{if }\ell_v^*(\xi)\ge k .
\]
Write $\mathcal P((\xi,v),j)$ for the pointed tree obtained by removing all strict descendants of $[v]_j$ and distinguishing $[v]_j$. Write $\mathcal D((\xi,v),j)$ for the subtree consisting of $[v]_j$ and all its descendants.
 
Given $\mathcal T_n$, mark a uniform vertex $V_n$. 
On $\{\ell^*_{V_n}(\mathcal T_n)\ge k\}$ put $U_k^n=U_k(V_n)$.
Cut at $[V_n]_{U_k^n}$ and distinguish this vertex in the remaining tree
$\mathcal P_k^{(n)}=\mathcal P((\mathcal T_n,V_n),U_k^n)$.
The tree $\mathcal D_k^{(n)}=\mathcal D((\mathcal T_n,V_n),U_k^n)$ is the subtree of $\mathcal{T}_n$ rooted at the cut vertex $[V_n]_{U_k^n}$. On $\{\ell^*_{V_n}(\mathcal T_n)< k\}$, set
$\mathcal P_k^{(n)}=\Delta$, a cemetery value.

	As in \cite[\S6, p.~10]{legall}, let $\Gamma_{n,k}$ consist of pointed
trees $\theta$ rooted at label $x_0$, with $\#\theta\le n$, whose
distinguished leaf $v_0(\theta)$ is the first vertex on its ancestral
line with label of norm at least $k$. Let $\Theta_{n,k}$ consist of
the pairs $(\theta,\gamma)$ with $\theta\in\Gamma_{n,k}$ and $\gamma$
a labelled tree rooted at label $\ell_{v_0(\theta)}(\theta)$ of size $\#\gamma=n-\#\theta+1$.

 \begin{lemma}[Stopped pruning]\label{lem:prune}
	Recall that $\mathcal P_k^\infty$ is the Kesten tree pruned at the first time $\tau_k$ the spine random walk hits $\{|y|\ge k\}$. Write $a_j=\mathbb{P}(\#\mathcal{T}=j)$, $j\ge 1$. Fix $n>1$ such that $a_n>0$. 
	For every set $A$ of finite pointed labelled trees,
	\begin{equation}\label{eq:pruning}
		\Pp_{x_0}(\ell^*_{V_n}(\mathcal T_n)\ge k,\,\mathcal P_k^{(n)}\in A)
		=\sum_{m=1}^n\frac{m a_m}{n a_n}\,
		\Pp_{x_0}(\mathcal P_k^\infty\in A,\,\#\mathcal P_k^\infty=n-m+1).
	\end{equation}
\end{lemma}
\begin{proof}
	This is given in \cite[\S6, page 10]{legall}. For completeness we briefly prove it here. 
	Fix a pair $(\theta,\gamma)\in \Theta_{n,k}$. Write $\theta\subset\mathcal T$ if cutting $\mathcal T$ at the distinguished vertex $v_0(\theta)$ gives a pruned tree agreeing with  $\theta$. When this happens, let $\mathcal D_{\mathcal T}(v_0(\theta))$ be the descendant subtree rooted at $v_0(\theta)$ in $\mathcal{T}$.
	On $\{\theta\subset\mathcal T,\ \mathcal D_{\mathcal T}(v_0(\theta))=\gamma\}$, we have $\#\mathcal T=n$ and 
	exactly the $\#\gamma$ vertices of $\gamma$ can serve as  $V_n$ such that $\mathcal P_k^n=\theta$. Since $V_n$ is uniform, we have 
	\begin{align}
		&\Pp_{x_0}(\ell^*_{V_n}(\mathcal T_n)\ge k,\ \mathcal P_k^{(n)}=\theta,\ \mathcal D_k^{(n)}=\gamma)\notag\\
		&\qquad=	\frac{1}{a_n}\Ee_{x_0}\!\left[
		\frac{\#\gamma}{n}\,\ind_{\{\theta\subset\mathcal T,\ \mathcal D_{\mathcal T}(v_0(\theta))=\gamma\}}\ind_{\{\#\mathcal T=n\}}
		\right]\notag\\
		&\qquad=\frac{\#\gamma}{n a_n}\,\Pp_{x_0}(\mathcal P_k^\infty=\theta)\,
		\Pp_{\ell_{v_0(\theta)}(\theta)}(\mathcal T=\gamma).\label{eq:connection}
	\end{align}
	The last equality uses the branching property of $\mathcal{T}$ at $v_0(\theta)$ and the identity
	$\Pp_{x_0}(\theta\subset\mathcal T)=\Pp_{x_0}(\theta\subset\mathcal T_{\infty})=\Pp_{x_0}(\mathcal P_k^\infty=\theta)$; 
	indeed, if $\mathcal P_k^\infty=\theta$, then $v_0(\theta)$ is on the spine and at each ancestor of $v_0(\theta)$ with $i$ children, choosing the child specified
	by $v_0(\theta)$ gives weight $i\mu(i)/i=\mu(i)$, so the identity holds. Summing over $\gamma$ of size
	$m$ gives the factor $m a_m/(n a_n)$. 
	Group the trees $\theta\in A\cap\Gamma_{n,k}$ by $\#\theta=n-m+1$ to
	obtain \eqref{eq:pruning}.
\end{proof}

\begin{lemma}\label{lem:volume}
For $b,N\ge1$,
\begin{equation}\label{eq:volume}
 \sup_{|y|<b}\Pp_y(\#\mathcal P_b^\infty >N)\le C(1+b^2)N^{-1/2}.
\end{equation}
\end{lemma}
\begin{proof}
Optional stopping of $|S_j|^2-4\sigma^2j$ at $\tau_b\wedge k$ gives
$\Ee_y[\tau_b]\le(b+D)^2/(4\sigma^2)$ on letting $k\to\infty$. Let
$J=\sum_{j<\tau_b}(U_j-1)$ be the number of side children before exit.
The $U_j$ are independent of $S$, so $\Ee_y [J]=\eta^2\Ee_y[\tau_b]$.
Conditional on the spine, the $J$ side trees have
independent sizes denoted by $X_1,\ldots,X_J$, each distributed as $\#\mathcal{T}$. Thus
$\#\mathcal P_b^\infty=1+\tau_b+\sum_{i=1}^J X_i$. On event $\{\#\mathcal P_b^\infty>N\}$, replacing each $X_i$ by
$X_i\wedge N$ leaves this sum, including $1+\tau_b$, at least $N$. It follows that
\[
N\Pp_y(\#\mathcal P_b^\infty>N)
\le 1+\Ee_y[\tau_b]+\Ee_y[J]\,\Ee[\#\mathcal{T}\wedge N]
\le C(1+b^2)\sqrt N,
\]
where the last inequality uses the truncated first-moment bound following \eqref{eq:GW-local}.
\end{proof}

Fix $\lambda>0$ to be chosen small in Section~\ref{sec:lower}, and put
$R=\lambda n^{1/4}$, $r=R/(\log n)^2$. These radii satisfy
$\log r/\log R\to1$. At the inner radius \eqref{eq:volume} gives
\begin{equation}\label{eq:inner}
 \Pp_{x_0}(\#\mathcal P_r^\infty>n/4)=O((\log n)^{-4}).
\end{equation}

The local estimate \eqref{eq:GW-local} gives, uniformly for $n/2\le m\le n$, 
\begin{equation}\label{eq:density}
 \frac{m a_m}{n a_n}=\sqrt{n/m}\,(1+O(n^{-1/2}))\ge1-Cn^{-1/2}.
\end{equation}
Now apply \eqref{eq:pruning} with $k=r$ and $A= \{\theta\colon 0\in \mathcal{R}(\theta)\}$, the set of labelled trees that have $0$ in its range. Then the left-hand side of  \eqref{eq:pruning} always guarantees that $\mathcal{T}_n$ hits zero. Recall that $H_k$ gives the set of labels for $\mathcal P_k^\infty$. Then we have 
	\begin{equation*}
\Pp_{x_0}(0\in \mathcal{R}(\mathcal{T}_n))
\ge 	\Pp_{x_0}(\ell^*_{V_n}(\mathcal T_n)\ge k,\,\mathcal P_k^{(n)}\in A)
	=\sum_{m=1}^n\frac{m a_m}{n a_n}\,
	\Pp_{x_0}(0\in H_k,\,\#\mathcal P_k^\infty=n-m+1).
\end{equation*}
Then, applying \eqref{eq:density} gives
\[
 \begin{aligned}
 1-\Pp_{x_0}(0\not\in \mathcal{R}(\mathcal{T}_n))
 &\ge (1-Cn^{-1/2})\,\Pp_{x_0}(0\in H_r,\,\#\mathcal P_r^\infty\le n/2).
 \end{aligned}
\]
Taking complements and using \eqref{eq:inner} gives
\begin{align}
\Pp_{x_0}(0\not\in \mathcal{R}(\mathcal{T}_n))
&\le 1- \Pp_{x_0}(0\in H_r,\,\#\mathcal P_r^\infty\le n/2) + Cn^{-1/2} \notag \\
&\le 
 \Pp_{x_0}(0\not\in H_r) +O((\log n)^{-4})+O(n^{-1/2}).\label{eq:upper}
\end{align}
Since $r=\lambda n^{1/4}/(\log n)^2$, we have $\log r\sim\tfrac14\log n$ for every fixed $\lambda>0$. Proposition~\ref{prop:barriers}, specifically \eqref{eq:fixed}, yields
\begin{equation}\label{eq:inner-constant}
	(\log n)^2 u_r(x_0)
	=\left(\frac{\log n}{\log r}\right)^2 (\log r)^2 u_r(x_0)
	\longrightarrow 16h(x_0).
\end{equation}
Multiplying \eqref{eq:upper} by $(\log n)^2$ makes both error terms tend to zero. Hence
\[
\limsup_{n\to\infty}(\log n)^2\,
\Pp_{x_0}\bigl(0\notin\Ran(\mathcal T_n)\bigr)\le 16h(x_0).
\]

\section{The lower bound for the conditioned tree}\label{sec:lower}

We use again the decomposition of Le Gall
\cite[\S6, p.~10]{legall} that is given in the proof of  Lemma~\ref{lem:prune}. If the ancestral line of $V_n$ reaches radius $R=\lambda n^{1/4}$, then
$\mathcal T_n$ avoids the origin precisely when both the pruned tree and
the descendants of its distinguished vertex avoid the origin. 
Then we deduce from \eqref{eq:connection} by summing over all   descendant trees $\gamma$ that avoid zero that 
	\begin{align}
&\Pp_{x_0}\bigl(0\notin\Ran(\mathcal T_n)\bigr) \notag	\\
&\ge \sum_{(\theta,\gamma)\in \Theta_{n,R}} \ind_{\{0\not\in \Ran(\theta)\cup \Ran(\gamma)\}} \Pp_{x_0}(\ell^*_{V_n}(\mathcal T_n)\ge R,\ \mathcal P_R^{(n)}=\theta,\ \mathcal D_R^{(n)}=\gamma)\notag\\
	&=\sum_{\theta\in \Gamma_{n,R}}  \frac{n+1 -\#\theta}{n a_n}\, \ind_{\{0\not\in \Ran(\theta)\}} \Pp_{x_0}(\mathcal P_R^\infty=\theta)\,
	\Pp_{\ell_{v_0(\theta)}(\theta)}\bigl(0\notin\Ran(\mathcal T),\,\#\mathcal T=n+1 -\#\theta\bigr)\label{eq:lowerbdd-sum}.
\end{align}

For every fixed $\lambda>0$,
\begin{equation}\label{eq:uniform}
	\lim_{m\to\infty}\ 
	\sup_{|y|\ge\lambda m^{1/4}}
	\Pp_y\bigl(0\in\Ran(\mathcal T_m)\bigr)=0 .
\end{equation}
Le Gall \cite[(14)]{legall}
gives the upper bound $<1$ by using the Brownian snake scaling limit. We use the same arguments. 
Under $\Pp_0$, let $\mathcal A_m=m^{-1/4}\Ran(\mathcal T_m)$. By Croydon \cite[Corollary~10.3]{croydon}, the spatial range converges in distribution in the Hausdorff metric to a random compact set $\mathcal A$, a positive constant multiple of the range of a four-dimensional Brownian snake driven by a normalized Brownian excursion. This is the multidimensional version of the discrete-snake limit of Janson and Marckert \cite[Theorem~2]{jm}. The hypotheses hold by the exponential moment of $\mu$ and our assumptions on $\gamma$.


Suppose by contradiction that \eqref{eq:uniform} failed, then there would be a sequence of 
$m\to\infty$ and sites $y_m$ with $|y_m|\ge\lambda m^{1/4}$ such that 
$\Pp_{y_m}\bigl(0\in\Ran(\mathcal T_m)\bigr)=\Pp_{0}\bigl(z_m\in\mathcal{A}_m\bigr)>c>0$, where $z_m=-m^{-1/4}y_m$. 
If $|z_m|\to\infty$, then tightness of $\max_{y\in\mathcal A_m}|y|$ gives a contradiction. Otherwise, by passing to a subsequence we have $z_m\to z$ with $|z|\ge\lambda$. By the weak convergence $\mathcal{A}_m $ to the compact set $\mathcal{A}$, we deduce $\Pp_{0}\bigl( z\in \mathcal{A} \bigr)>0$. 
But each fixed point is polar for the four-dimensional Brownian snake \cite[pp.~308--309]{lg-trees}, so  $\Pp(z\in\mathcal A)=0$, which gives a contradiction. So we complete the proof of 
\eqref{eq:uniform}.  

In \eqref{eq:lowerbdd-sum}, restrict to $\#\theta\le n/2$ and group $\theta$ according to $m=n+1-\#\theta$.
Then $n/2\le m\le n$ and the distinguished vertex has label of norm at least
$R=\lambda n^{1/4}\ge\lambda m^{1/4}$. By \eqref{eq:uniform}, its descendant
tree, conditional on size $m$, avoids zero with probability $1-o_\lambda(1)$,
uniformly over these $m$ and labels. Thus \eqref{eq:density} gives
\begin{align}
 \Pp_{x_0}(0\not\in \mathcal{R}(\mathcal{T}_n))\ge
&\sum_{n/2+1\le m\le n}
\frac{m a_m}{n a_n}\,\Pp_{x_0}(0\notin H_R,\, \#\mathcal P_R^\infty=n-m+1) 		\inf_{|y|\ge\lambda m^{1/4}} \Pp_{y}\bigl(0\notin\Ran(\mathcal{T}_m)\bigr)\notag\\
&\ge (1-o_\lambda(1))\,
\Pp_{x_0}\bigl(0\notin H_R,\,\#\mathcal P_R^\infty\le n/2\bigr), \label{eq:lbd-joint}
\end{align}
where $o_\lambda(1)\to0$ as $n\to\infty$ for each fixed $\lambda>0$.

%

This reduces the lower bound to the estimate for the joint probability, which is the analogue of the quantity in \cite[\S6, (15)]{legall}. Le Gall controls the latter event at a
sequence of geometric radii. Here the estimate \eqref{eq:shell} allows one to get the desired lower bound, by just a single intermediate radius $r=R/(\log n)^2$. 

Indeed, as we have used in \eqref{eq:upper}, the union bound and \eqref{eq:inner} lead to  
\begin{equation}\label{eq:lbd-r}
	\Pp_{x_0}(0\notin H_r,\, \#\mathcal P_r^\infty\le n/4)
	\ge \Pp_{x_0}(0\notin H_r)- \Pp_{x_0}(\#\mathcal P_r^\infty> n/4)
	\ge \Pp_{x_0}(0\notin H_r)  -O((\log n)^{-4}). 
\end{equation}
By \eqref{eq:inner-constant}, the probability on the left of \eqref{eq:lbd-r} is asymptotic to $16h(x_0)/(\log n)^2$, already giving the correct term. 
It remains to relate it to the outer radius $R$ event in \eqref{eq:lbd-joint}.

Let $\mathcal F_r=\sigma(\mathcal P_r^\infty)$. The spine is cut at $\tau_r$ and the distinguished vertex has label $y:=S_{\tau_r}$  with $|y|\in [r,r+D]$. 
By the strong Markov property of the spine and independence of the side trees, conditionally on $\mathcal F_r$,  the subtree rooted at the distinguished vertex has the law of a Kesten tree under $\mathbb{P}_y$.
Let $\mathcal{P}_{r,R}$ be the set of vertices of $\mathcal{T}_{\infty}$ that consists of the interval $[\tau_r, \tau_{R}]$ of the spine, together with all side trees attached at heights $\tau_r, \ldots ,\tau_{R}-1$. Write $H',M'$ for the range and size of $\mathcal{P}_{r,R}$. Thus $(H',M')$ conditionally on $\mathcal F_r$ has the law of $(H_R,\#\mathcal{P}_R^{\infty})$ under $\Pp_y$.

For large $n$ we have $r+D<R$. Since $\log r/\log R\to1$,
Equation~\eqref{eq:shell} with $t=1$ gives
$\delta_n:=\sup_{z\in A_r}(1-\Pp_{z}(0\notin H_R))\to0$. Together with
\eqref{eq:volume} at $b=R$ and $N=n/4$, this gives
\[
 \begin{aligned}
 \Pp_{x_0}(0\in H'\mid\mathcal F_r)&=1-\Pp_{y}(0\notin H_R)\le\delta_n,\\
 \Pp_{x_0}(M'>n/4\mid\mathcal F_r)
 &\le \frac{C(1+R^2)}{\sqrt{n/4}}
   =2C\lambda^2+2Cn^{-1/2}.
 \end{aligned}
\]
For the event $B=\{0\notin H',\,M'\le n/4\}$, the conditional union bound therefore gives
\[
\Pp_{x_0}(B\mid\mathcal F_r)\ge 1-\delta_n-2C\lambda^2-2Cn^{-1/2}.
\]
The constant $C$ in Lemma~\ref{lem:volume} is independent of $\lambda$.

Let $A=\{0\notin H_r,\, \#\mathcal P_r^\infty\le n/4\}\in\mathcal F_r$. The two pieces
share exactly one vertex, so $H_R=H_r\cup H'$ and $\#\mathcal P_R^\infty=\#\mathcal P_r^\infty+M'-1$.
Thus $A\cap B\subseteq\{0\notin H_R,\,\#\mathcal{P}_R^{\infty}\le n/2\}$ and
\[
\Pp_{x_0}(A\cap B)
=\Ee_{x_0}\!\left[\ind_A\,\Pp_{x_0}(B\mid\mathcal F_r)\right]
\ge (1-\delta_n-2C\lambda^2-2Cn^{-1/2})\,\Pp_{x_0}(A).
\]
 Combining this bound with
	\eqref{eq:lbd-joint} and \eqref{eq:lbd-r}, multiplying by $(\log n)^2$, and
	letting $n\to\infty$ gives, for each $\lambda>0$ with $2C\lambda^2<1$, 
	\begin{equation}\label{eq:lower}
		\liminf_{n\to\infty}(\log n)^2\,
		\Pp_{x_0}\bigl(0\notin\Ran(\mathcal T_n)\bigr)
		\ge (1-2C\lambda^2)\,16h(x_0).
	\end{equation}
	Here we used \eqref{eq:inner-constant} and the fact that $\delta_n\to0$ for
	each fixed $\lambda$. Letting $\lambda\downarrow0$ gives the matching lower
	bound and proves Theorem~\ref{thm:main}.

\begin{remark}
	To prove \eqref{eq:uniform}, we have used the fact that a single point is polar for the four-dimensional Brownian snake, which is not the case for lower dimensions. 
	With $R=\lambda n^{1/4}$ and $r=R/(\log n)^2$, the probability of avoiding zero from $A_r$ until the spine exits the ball of radius $R$ tends uniformly to one in dimension four. In dimensions $d\le3$, fix $0<\varepsilon<\alpha$. By \cite[Proposition~3]{legall}, the probability of crossing from $A_s$ to radius $2s$ without a hit is at most $2^{-(\alpha-\varepsilon)}$ for all large $s$. Iterating the strong Markov property over the dyadic radii between $r$ and $R$ gives $\sup_{y\in A_r} u_R(y)=O((r/R)^{\alpha-\varepsilon})\to0$. Moreover, the error $O((\log n)^{-4})$ in \eqref{eq:upper} is negligible on the four-dimensional scale. The polynomial scale in lower dimensions requires a sharper error estimate. 
\end{remark}

\paragraph{Acknowledgement}
This work was partially supported by the National Key R\&D Program of China (2022YFA 1006500), the National Natural Science Foundation of China (Grant Nos.\ 12288201, 12631006, and 12301169), and a CAS Scholarship. 
 Part of this work was completed during the author’s visit to the Technical University of Munich. The author thanks for its hospitality.

\paragraph{Declaration of generative AI use}
In this paper, GPT-6 Astra is used to assist with developing the proofs and with drafting and revising the manuscript. The author has carefully reviewed all AI-assisted material and takes responsibility  for the final manuscript.

\end{document}